# Automatic Material Classification System using Electromagnetic Field combined with Computer Vision for Mixed-model Production Lines

Ki-Han Lee[1], Changhyeon Kim[2], Jongchan Park[1], Junyoung Park[3], Ji Yong Jeong[3], Hyunwoo So[3], Eun-Ho Lee[1,2,4]

[1]Department of Intelligent Robotics, Sungkyunkwan University, Suwon, 16419, Korea, [2] Department of Mechanical Engineering, Sungkyunkwan University, Suwon-si, 16419, Republic of Korea, [3] LG Electronics Inc., Pyeongtaek, 17709, Korea, [4] Department of Smart Fab. Technology, Sungkyunkwan University, Suwon, 16419, Korea

Correspondence to: Eun-Ho Lee / e.h.lee@skku.edu

## Abstract

Recent manufacturing trends emphasize mixed-model production systems that support small-batch, high-variety manufacturing on a single line. In this context, since various materials are processed together, it is crucial to develop technologies that can automatically classify and sort them with high accuracy. However, research in this area remains limited. This study proposes an automatic real-time material classification system for mixed-model production lines in the home appliance industry. The system aims to accurately classify appropriate materials based on the specific product model. To achieve this, material types must be identified in real time and in a non-destructive manner during production. Accordingly, the proposed system combines material-dependent electromagnetic impedance characteristics with vision-based color information and classifies material types using machine learning algorithms. The system successfully classified 20 material types with an F1-score of approximately 97% under laboratory conditions, demonstrating its potential for real-time material classification in mixed-model production applications.

## 1. Introduction

Manufacturers face the challenge of improving product quality and productivity while simultaneously reducing manufacturing costs. One of the main reasons for this difficulty is the growing diversification of customer needs driven by changing market trends [1]. This diversification in customer demands inevitably results in product diversification, making manufacturing flexibility a critical requirement. However, conventional single-product mass production lines cannot provide the required level of flexibility. As a result, several studies have begun to focus on mixed-model production systems [2–5].

Recent studies have continued to explore solutions to the inherent challenges of mixed-model production systems. For instance, a Markov Decision Process model has been applied to develop a reconfiguration method for such lines, addressing task disruptions caused by environmental variability [6]. In remanufacturing, variability in assembly time—arising from differences in product type, quality, and assembly methods—has been addressed through time evaluation techniques and multi-objective line-balancing models for remanufacturing mixed-model assembly (RMMA) systems [7]. Other studies have focused on mitigating environmental instabilities in mixed-model production using collaborative robots [8]. Quality variations resulting from in-line product changes have also been investigated [9], [10]. In the steel industry, mixed-integer linear programming (MILP)-based approaches have been proposed to minimize demand, equipment, and inventory costs under mixed-model conditions [11].

Although substantial research has been devoted to logistics and process planning, progress in addressing material and mechanical aspects remains relatively limited. Studies on identifying material types with different mechanical characteristics within mixed-model systems remain scarce. Whereas previous studies have focused primarily on logistics and scheduling, we combine electromagnetic sensing with computer vision to identify sheet materials for in-line applications.

Real-time material classification in mixed-model production systems is essential for maintaining product quality. The use of defective or mechanically inadequate materials can increase defect rates and cause production disruptions. In the household appliance industry, where sheet metal is widely used, issues such as springback and cracking frequently arise—both closely related to mechanical properties such as yield stress and tensile strength [12–15]. Experimental studies of multi-stage single-point incremental forming have shown that sheet thickness and process parameters influence material thinning and forming force [16], as well as surface roughness and forming time [17]. Mechanical properties such as yield strength and tensile strength are typically evaluated through destructive mechanical testing [18–21], which is unsuitable for in-line applications. Consequently, nondestructive, real-time measurement technologies are required.

Various sensing techniques have been investigated for non-destructive material evaluation. Ultrasonic testing assesses elastic modulus and microstructure based on wave reflections [22–23], while fiber Bragg grating sensors detect strain through spectral shifts [24]. However, both methods require direct contact, which limits their suitability for real-time production environments. In contrast, eddy current testing (ECT) enables rapid, noncontact detection of microstructural and mechanical properties across diverse materials [25–26], including the assessment of stress corrosion in low-carbon steels [27] and magnetic variations in martensitic structures [28]. Previous studies have also demonstrated correlations between electromagnetic field responses and plastic deformation [29–31], and recent modeling efforts have utilized this relationship to predict material deformation behavior [32]. While these approaches support non-destructive evaluation, they demand careful signal interpretation and attention to measurement reliability. Integrating multiple sensing modalities with an automated system can further enhance system robustness under industrial conditions. Vision-based material identification has also been applied to machining. Penumuru et al. [33] classified aluminum, copper, wood, and mild steel using average RGB image features and a decision-tree classifier, and used the identified material to calculate the drilling spindle speed.

This study presents an automatic real-time material classification system designed for mixed-model production lines in the household appliance industry. It identifies incoming sheet materials without damaging them, so that the material can be checked against the product specification. By continuously monitoring electrical impedance, the system extracts material-dependent electromagnetic characteristics, which are combined with vision-based color information for material classification. Surface variation or noise can make impedance signals ambiguous. We therefore use a camera to obtain surface color as an additional input. This approach is supported by prior studies on vision-based color recognition [34] and robust segmentation models capable of detecting objects in degraded image conditions by effectively suppressing visual noise [35], [36]. A single random forest classifier takes both the color category and the impedance features as inputs. This multimodal feature-fusion strategy provides complementary cues for material discrimination under the evaluated laboratory conditions. The proposed method successfully classified 20 different materials with an F1-score of approximately 97% under laboratory conditions, demonstrating its potential for application to mixed-model manufacturing lines. This study makes three contributions:

**(1)** We combine electromagnetic impedance and surface color in a single classifier for identifying sheet materials in mixed-model production.

**(2)** We use color to distinguish candidates whose impedance responses overlap and impedance to distinguish materials within the same color category.

(3) We evaluate the approach on 20 types of galvanized iron (GI) sheet used in home appliance manufacturing. Under laboratory conditions, the classifier achieved an F1-score of approximately 97% and required less than 1 s per prediction.

## 2. Hardware design

### 2.1 System overview

Figure 1 shows the proposed system and includes photographs of the vision and electromagnetic sensing setups used in the laboratory experiments. Accurate material classification is particularly important at the early stages of production. To achieve this, the proposed system measures the electrical impedance of materials using an electromagnetic field to obtain material-dependent characteristics, while simultaneously capturing color information through a vision-based approach. Because materials are typically painted prior to the forming process, color serves as a key discriminative feature for classification.

The vision module uses image segmentation and low-light enhancement to improve image clarity under poor lighting conditions.

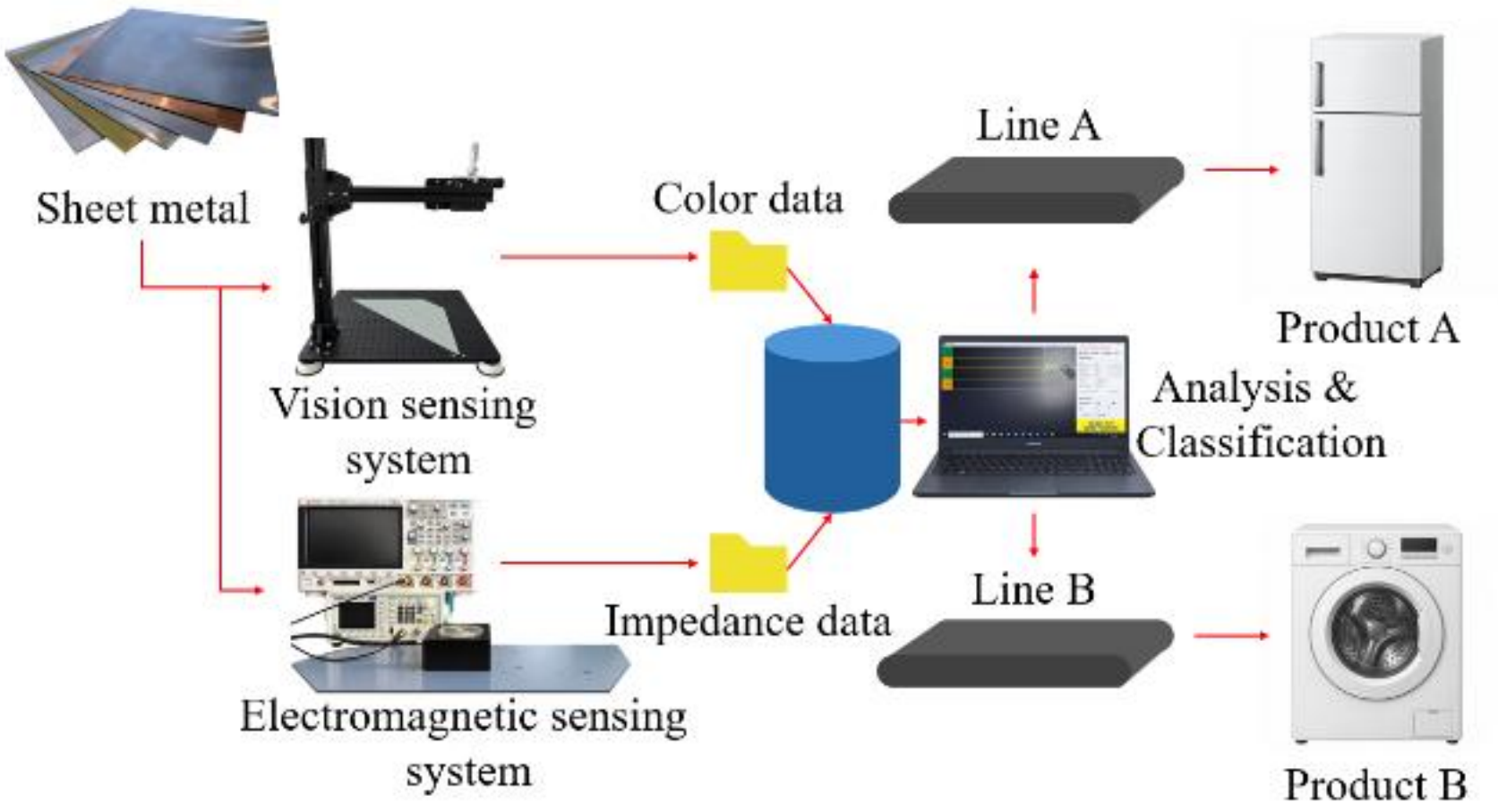

Fig. 1. System schematic with photographs of the laboratory vision and eddy current sensing setups.

Color helps distinguish materials with overlapping impedance responses, whereas eddy current (EC) impedance helps distinguish materials of similar color. These are complementary roles, not successive processing stages: a single classifier receives both the color category and the EC impedance features (Sections 3 and 4).

## 2.2 Electromagnetic field sensing system

We designed an electromagnetic field sensing system to measure the electrical impedance of materials. The microstructure and condition of a material not only affect its electrical impedance but also influence its mechanical properties [32]. Sheet thickness affects the distribution of eddy currents, particularly when the thickness is comparable to the electromagnetic penetration depth. Zhang et al. [37] analytically modeled coil impedance and pulsed eddy-current responses in multilayered conductive structures and validated the model experimentally for metal-loss evaluation in multilayered steels. Chemical composition is not an input to the classifier, but changes in composition can affect conductivity, magnetic permeability, and microstructure and thus affect the measured impedance. We did not vary these properties independently. Fig. 2(a) shows the setup of the electromagnetic field sensing system, while Fig. 2(b) illustrates the conceptual design of the probe used to measure the material’s electrical impedance. As shown in Fig. 2(b), the probe—comprising a drive coil and a pickup coil—interacts directly with the target material.

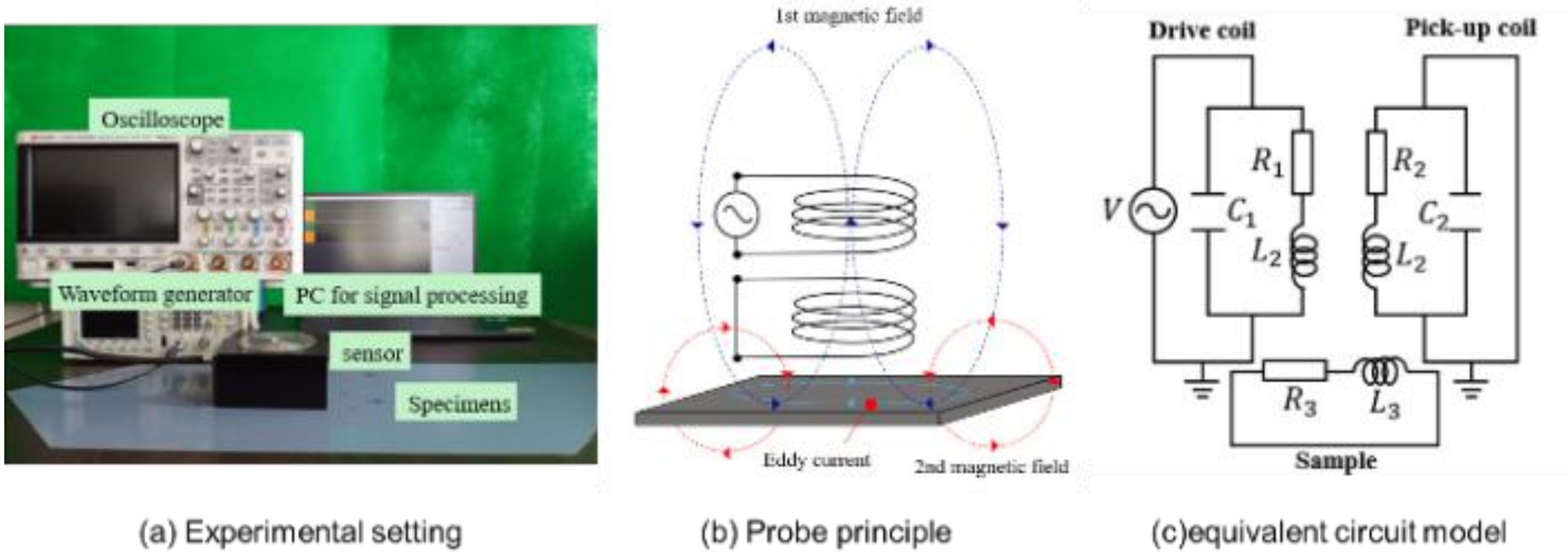

Fig. 2. Electromagnetic field sensing system

The electromagnetic fields satisfy Maxwell’s equations:

$$\nabla \times \boldsymbol{e} = -\frac{\partial \mathbf{b}}{\partial \mathrm{t}} \tag{1}$$

$$\nabla \cdot \boldsymbol{b} = 0 \tag{2}$$

$$\nabla \cdot \boldsymbol{d} = 0 \tag{3}$$

$$\nabla \times \boldsymbol{h} = -\frac{\partial \mathbf{d}}{\partial \mathrm{t}} + \mathbf{i} \tag{4}$$

**e** and **h** represent the electric and magnetic field intensities, respectively. **d** and **b** denote the electric displacement and magnetic flux density, respectively. **i** is the free current density. In Fig. 2(b), when an alternating current (AC) is applied to the drive coil, the primary magnetic field is induced by equations (1) and (2), which are related to Faraday’s law. When the target material is exposed to this magnetic field, the displacement current $\partial \mathbf{d} / \partial \mathrm{t}$ and the free current **i** are generated, as governed by equations (3) and (4). Since metallic materials are conductive, it is more effective to use **i** rather than the displacement current $\partial \mathbf{d} / \partial \mathrm{t}$. Therefore, the system in this study was designed with this approach in mind. The free current density **i** is influenced by the material’s impedance **Z** and the applied voltage **V**, as follows:

$$\mathbf{V} = \mathrm{Z} \ \ \mathbf{i} \tag{5}$$

Figure 2(c) shows the equivalent circuit used to relate Eq. (5) to the physical components of the sensing system:

$$\begin{bmatrix} V_1 \\ 0 \\ 0 \end{bmatrix} = \begin{bmatrix} Z_1 & -j\omega M_{12} & -j\omega M_{13} \\ -j\omega M_{12} & Z_2 & j\omega M_{23} \\ -j\omega M_{13} & j\omega M_{23} & Z_3 \end{bmatrix} \begin{bmatrix} i_1 \\ i_2 \\ i_3 \end{bmatrix} \tag{6}$$

$$M_{\alpha\beta} = \kappa \sqrt{L_\alpha L_\beta} \tag{7}$$

$$i_s = \frac{j\omega M_{1s}}{Z_s} i_1 - \frac{j\omega M_{2s}}{Z_s} i_2 \tag{8}$$

$$V = \left[ Z_1 + \frac{(\omega M_{13})^2}{Z_3} \right] i_1 - \left[ \frac{\omega^2 M_{13} M_{23}}{Z_3} - j\omega M_{12} \right] i_2 \tag{9}$$

The subscripts 1, 2, and 3 denote the drive coil, pickup coil, and material, respectively. M is determined by the magnetic coupling between the two coils, characterized by the coefficient κ, which ranges from 0 to 1 depending on the distance between the coils. The impedances of the drive and pickup coils can be calculated by summing the voltages in a closed loop, resulting in a net voltage of zero. Determining the individual terms in Eqs. (6)–(9) would allow the electromagnetic response to be related quantitatively to material properties. Solving Eqs. (6)–(9) gives

$$Z_2 = R + Xj \tag{10}$$

$$R = \frac{R_2}{(1-L_2C_2\omega^2)^2+R_2C_2^2\omega^2} + \frac{\omega^2 M_{23}R_3}{R_3^2+\omega^2L_3^2} \tag{11}$$

$$X = \frac{\omega\left(L_2-L_2^2C_2\omega^2-R_2^2C_2\right)}{(1-L_2C_2\omega^2)^2+R_2C_2^2\omega^2} - \frac{\omega^3 M_{23}L_3}{R_3^2+\omega^2L_3^2} \tag{12}$$

R is the resistance and X is the reactance of the material. L and C denote inductance and capacitance, respectively. The symbol $\omega$ denotes the angular frequency of the applied current. The impedance of the material affects the measured pickup-coil response. In addition, the operating frequency also impacts the measured impedance values, as discussed in [38]. To separate the contributions of circuits 2 and 3 in Eqs. (10)–(12), extensive material testing is required. Through this process, the precise characteristics of circuit 3 (the material) can be determined; detailed testing methodologies are provided in [32]. However, performing material tests for all 20 types would incur substantial costs. Moreover, rather than predicting exact material properties, this study prioritizes grouping materials based on relative comparisons, making precise term values less critical. Therefore, the measured pickup-coil impedance response $Z_2$ is compared on the impedance plane for material classification.

## 3. Automatic classification method

### 3.1 Material classes and classifier inputs

We investigated 20 types of galvanized iron (GI) sheet used in home appliance manufacturing. The sheets differ in mechanical properties such as yield strength and tensile strength. Neither property is an input to the classifier or a prediction target. Instead, the classifier distinguishes material types using electromagnetic impedance and surface color. Table 1 lists the four attributes used to label the material types: color (A–F), thickness (T1–T2), manufacturing process (M1–M2), and size (S1–S4). Exact specifications and the corresponding mechanical properties are proprietary.

Table 1. GI steel classification categories

| Color | Thickness | Steel manufacturing process | Size |
| --- | --- | --- | --- |
| A | T1 | M1 | S1 |
| B | T2 | M2 | S2 |
| C | | | S3 |
| D | | | S4 |
| E | | | |
| F | | | |

### 3.2 Vision-based color information for material classification

Figure 3 shows the complex impedance measured for the 20 material types using the sensing system described in Section 2. For the impedance distribution analysis shown in Fig. 3, three impedance measurements were collected from each sheet in separate measurement sessions. The impedance values are distributed according to material-dependent electromagnetic characteristics, which are influenced by factors such as electrical conductivity, magnetic permeability, microstructure, and other material conditions. However, some overlapping impedance data within the red circles in Fig. 3 correspond to materials with different characteristics, even though their impedance values coincide. This overlap occurs because the properties of the pick-up coil are equally reflected in the measured $\boldsymbol{Z_2}$ values.

Rather than characterizing each material separately, we use surface color as an additional input. The color category and impedance features enter the same random forest classifier. The classifier predicts the material type directly; no separate color-based filtering stage is used.

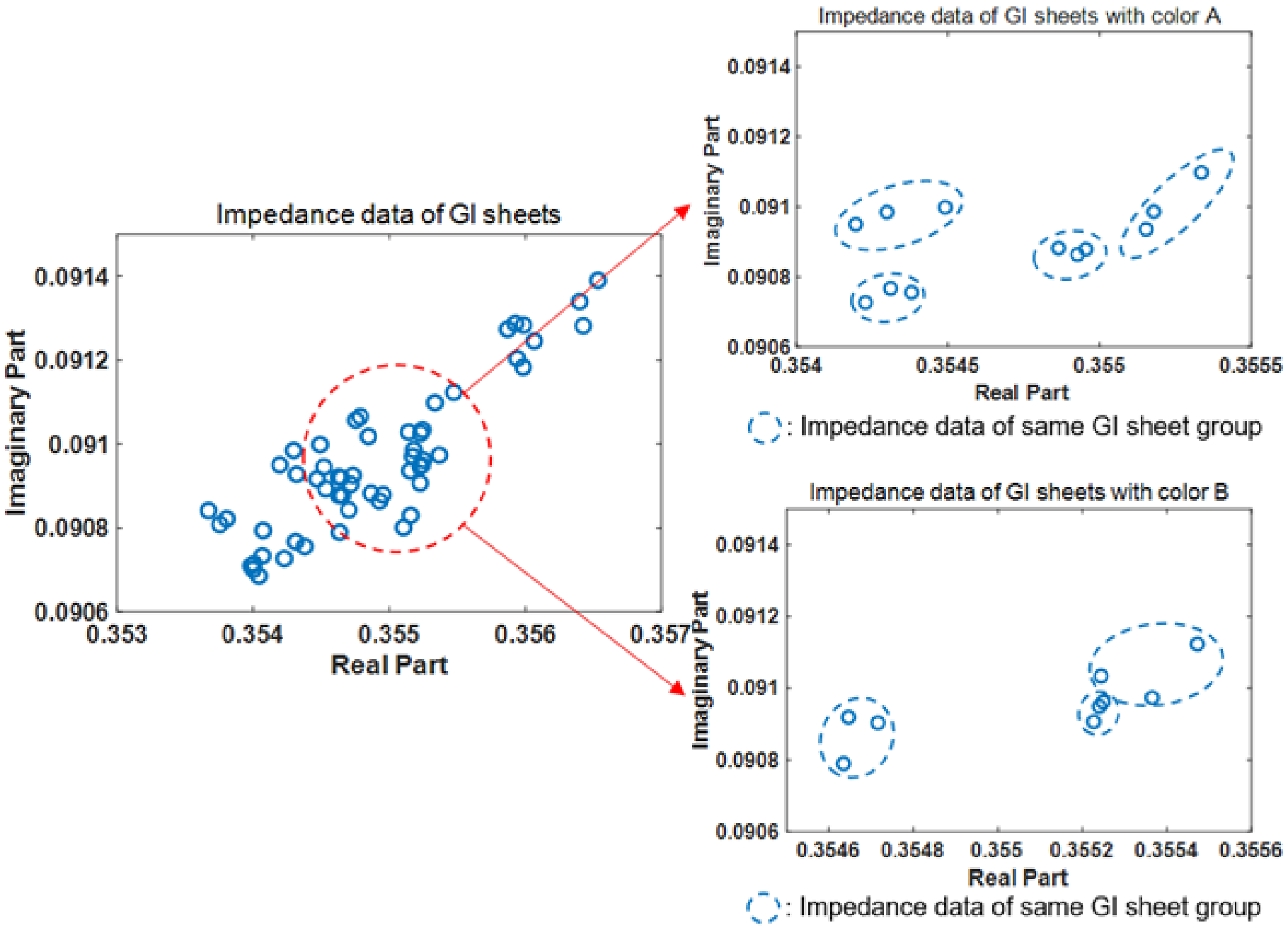

Fig. 3. Impedance responses and complementary color information for material classification

In the proposed system, real-time color recognition of steel sheets is essential for efficient downstream sorting. The high throughput and color diversity of incoming sheets make manual sorting prone to operator fatigue and errors, underscoring the need for automated sensing. Real-time validation of color recognition is therefore critical. Among available options, vision sensors offer greater flexibility than dedicated color sensors, as they can simultaneously detect geometry and dimensions—key requirements in mixed-model production systems.

The vision-based approach was evaluated for both color classification and dimensional measurement to verify its suitability for real-time sorting. While previous studies have reported high accuracy for clearly distinct colors [39–41], this work focuses on a more challenging case: distinguishing between white and gray steel sheets. Under the same lighting conditions, we photographed three specimens of each color three times, yielding nine images per color and 18 images in total. Images were resized to 1024 × 768 pixels to reduce computation, and camera checkerboard calibration corrected lens distortion and enabled pixel-to-millimeter conversion. As shown in Fig. 4, specimen masks were automatically generated using the Segment Anything Model v2 (SAM2) [42]. Spurious regions occupying $\leq 1\%$ of the image area were removed, and no boundary refinement was required, as SAM2 contours were sufficiently stable for subsequent measurements.

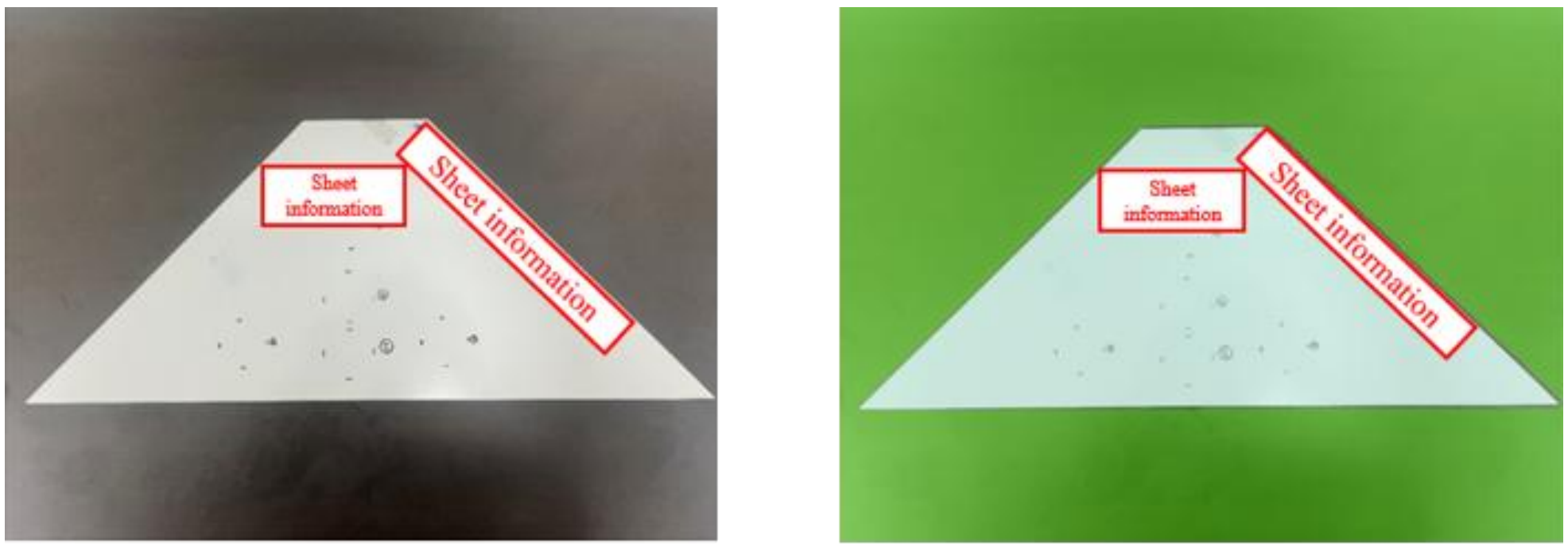

(a) Before segmentation

(b) After segmentation

Fig. 4. Example of a specimen mask

From the binary masks, external contours were extracted, and the minimum-area oriented bounding box (OBB) was computed to obtain rotation-invariant length and width. Axis-aligned bounding boxes were also recorded for reference. The mask area (pixel count) and perimeter (contour length) were calculated in pixels and converted to physical units using the calibration scale. To verify internal consistency, we compared the area estimated from the specimen length and width with the area of the mask.

For all images, dimensional measurement error was at most 1 mm and processing took less than 2 s per image. RGB pixels within each mask were converted to the hue–saturation–value (HSV) color space. Because the specimens exhibited near-neutral tones, hue and value alone were insufficient for reliable separation. Saturation provided the clearest separation between the two near-neutral groups, whereas hue served only as a secondary cue (Fig. 5). Accordingly, hue was summarized using circular statistics, and saturation and value were characterized using robust statistics (median and interquartile range), with greater emphasis on saturation for downstream classification. When necessary, highlight suppression was applied by excluding pixels with very low S and high V values.

Figure 5 shows the HSV distributions of the near-neutral white and gray sheets under controlled illumination. The approximate ranges read from the histograms were 32–46 for hue, 5–9.5 for saturation, and 190–230 for value, on the scales used in the figure. These are observed ranges, not calibrated thresholds or detection limits. The hue and value distributions overlapped substantially. Saturation separated the two groups more clearly. At low saturation, small changes in illumination, specular reflection, or camera response can affect hue, making it less informative for these specimens.

The materials belonged to six anonymized production color categories (A–F). Their numerical specifications and associations with individual grades are proprietary. The dedicated vision experiment tested only the near-neutral white and gray specimens under controlled illumination; it did not establish detection limits for all six categories.

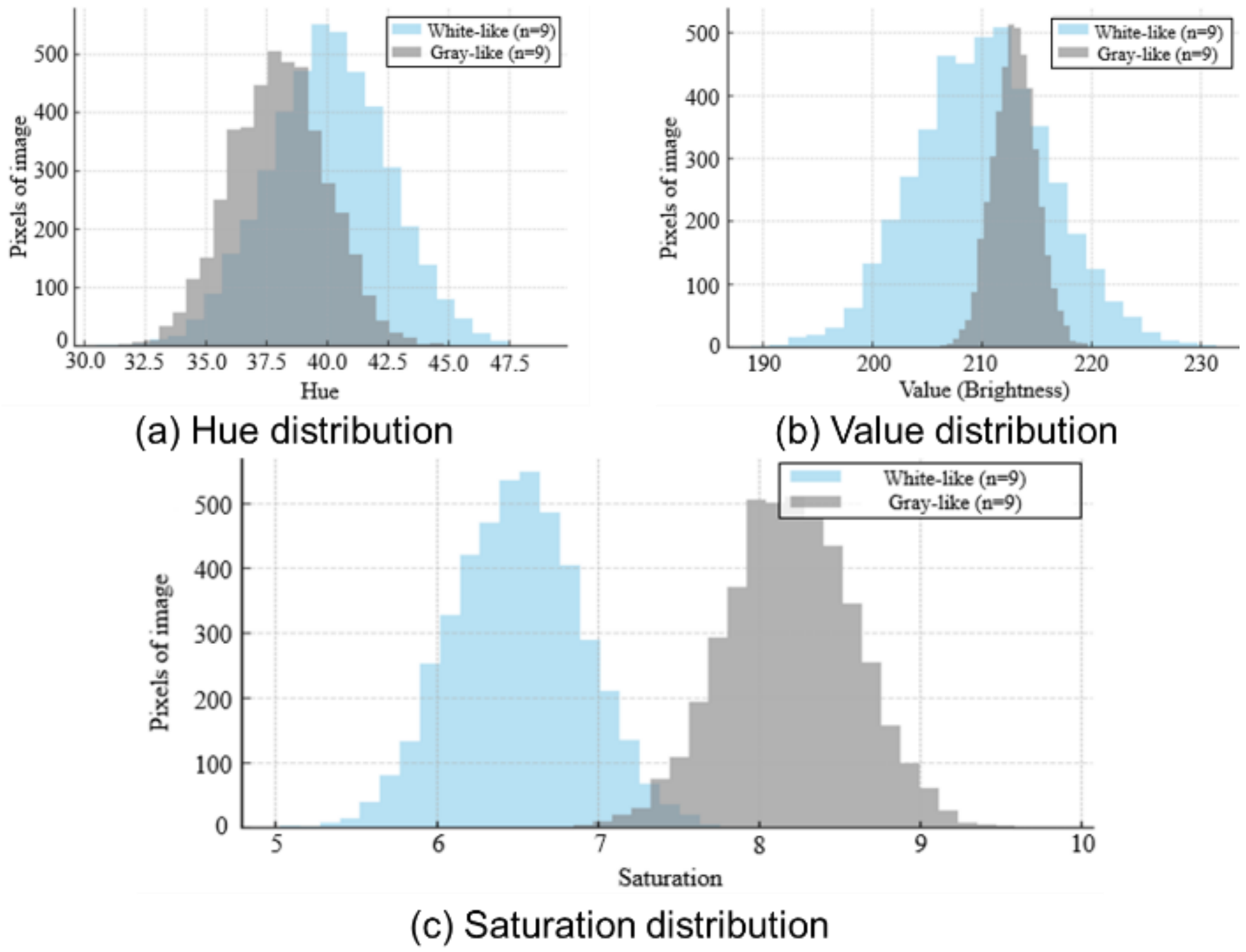

Fig. 5. HSV distributions of white-like and gray-like GI sheets: (a) hue, (b) value, and (c) saturation.

## 3.3 Ensuring data reliability through reference point alignment

We aligned the impedance measurements to a common reference to compare measurements taken at different times. For each sheet measurement, we also recorded a free-space reading with no sheet present. The reference point of the first measured material is designated as the absolute reference, and all subsequent reference points are adjusted to align with it. This concept is illustrated in Fig. 6. The black and red points represent materials from the same group but measured at different times. Although their measured values may initially appear to belong to different groups, aligning their reference points—as shown in the figure—correctly groups them together. The alignment reduces the offset between measurements from different sessions.

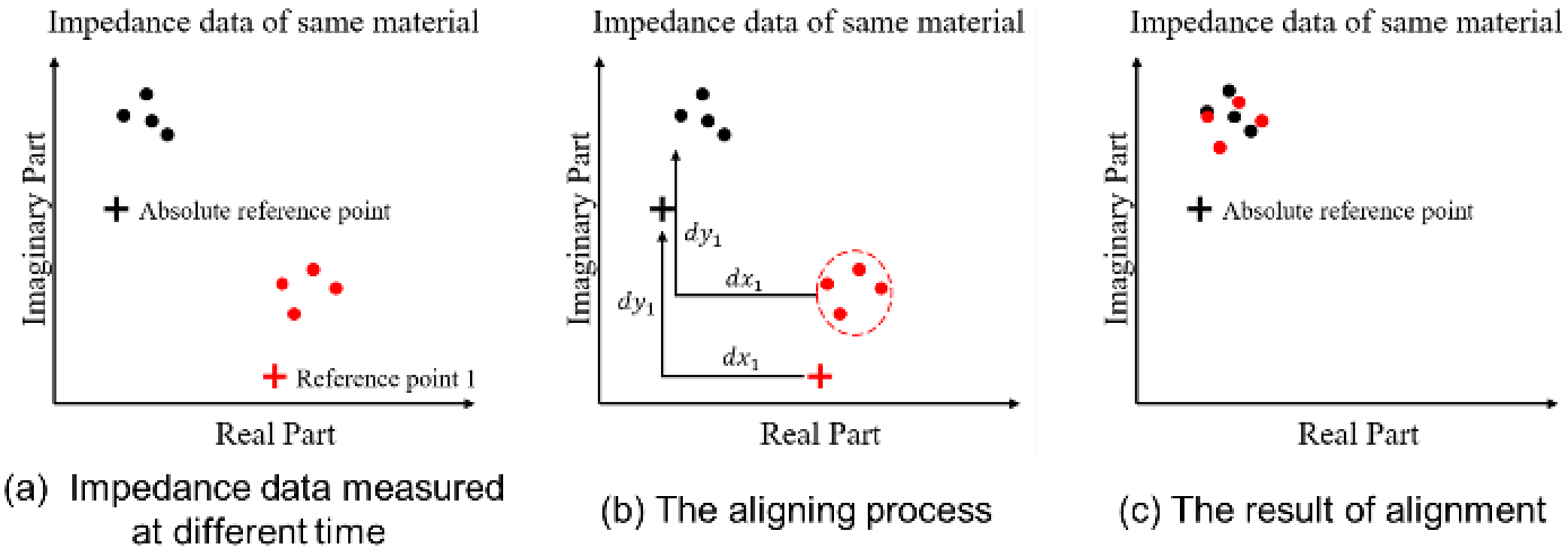

Fig. 6. Ensuring data reliability through reference point alignment

## 3.4 Selection of the inspection frequency

The impedance measured by the pickup coil depends on the excitation frequency. Consequently, at certain frequencies, data groups may not be well-formed, while at other frequencies, they may be more clearly distinguishable. Therefore, the system needs a quantitative way to evaluate the quality of measured data at different AC frequencies. To achieve this, a method was devised to quantitatively assess the degree of data group formation by using the silhouette coefficient and the distance between cluster centroids, two measures used to assess clustering [43], [44]. The silhouette coefficient, silh(x), is an index that quantitatively represents the degree of separation between data clusters, that is, how much overlap exists between groups and how well the data within each group are clustered together. It is mathematically expressed as follows:

$$silh(x_i) = \frac{v_i - u_i}{\max(u_i, v_i)} \tag{13}$$

$$u_i = \frac{\sum_{k=1}^{N} \sqrt{(x_i - c_k)^2}}{N} \tag{14}$$

$$v_i = \frac{\sum_{k=1}^{N} \sqrt{(x_i - d_k)^2}}{N} \tag{15}$$

Here, xi represents an arbitrary data point within a data group. The term ui denotes the average distance between xi and all other data points in the same group, while vi represents the average distance between xi and all data points in the nearest external group. The silhouette coefficient ranges from −1 to 1, where a value closer to 1 indicates a well-formed data group, whereas a value closer to -1 signifies significant overlap between groups. The silhouette coefficient has the advantage of quantitatively evaluating both cluster cohesion and separation using a single metric. However, when part of a data group is skewed, the silhouette coefficient can become distorted, resulting in unreliable evaluations. Consequently, selecting the optimal frequency based solely on the silhouette coefficient is challenging. To address this, the minimum distance between cluster centroids is introduced as an additional criterion.

First, frequencies at which the average silhouette coefficient of all data points in a material group ($X_{group}$) was less than zero were excluded. The minimum centroid distances between the remaining data groups were then compared, as shown in Fig. 7. The criterion favors the frequency at which the two closest group centroids are farthest apart.

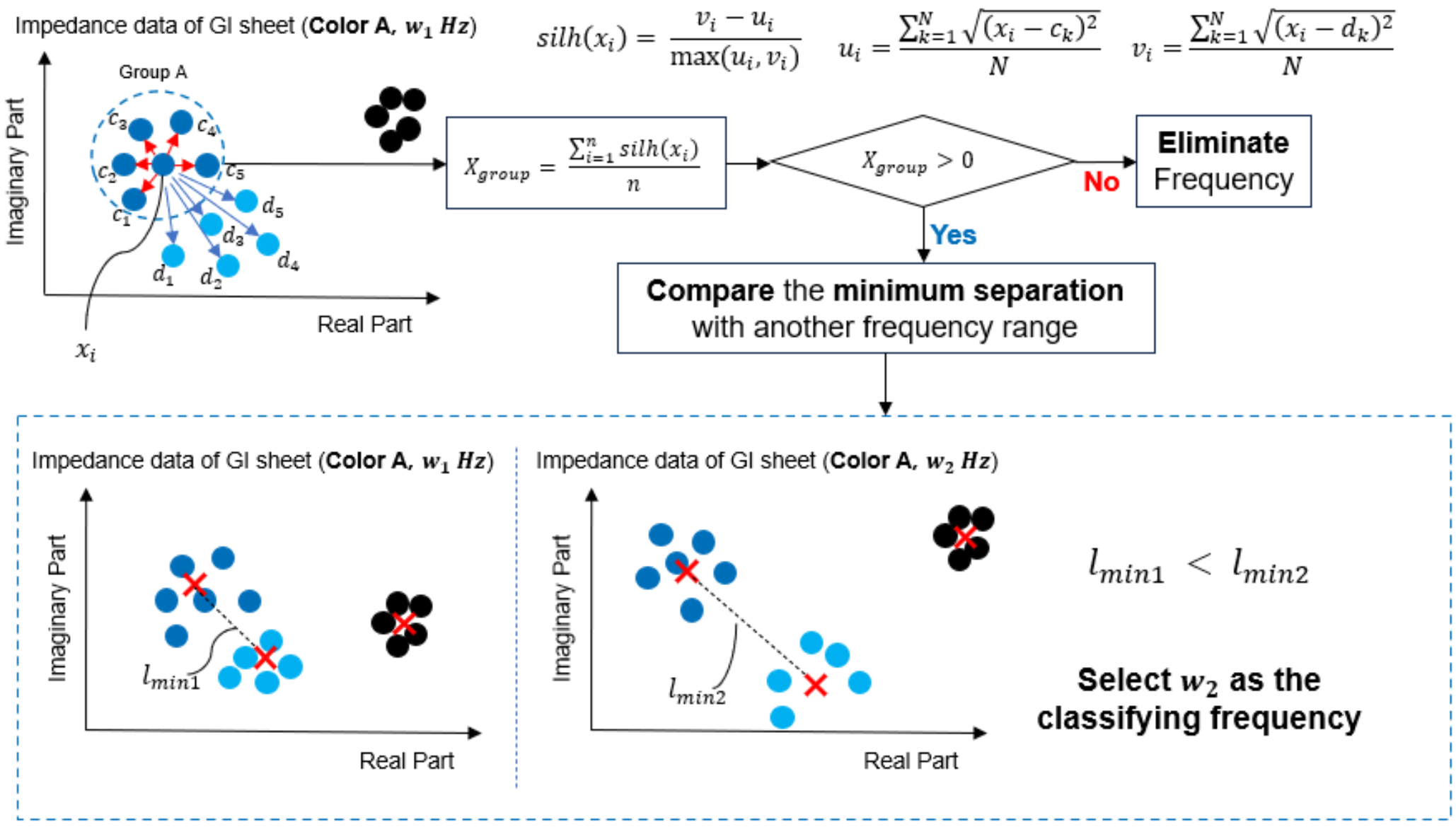

Fig. 7. Inspection frequency selection algorithm using silhouette coefficient and centroid distance

In this work, three frequencies (50 Hz, 100 Hz, and 200 Hz) were used to measure the impedance of the sheets based on penetration depth theory. For conductors, the effective penetration depth $\delta$ of the induced current due to the electromagnetic field can be calculated as follows:

$$\delta = \frac{1}{\sqrt{\pi f \mu \sigma}} \tag{16}$$

$$f = \frac{\omega}{2\pi} \tag{17}$$

$$\mu = \mu_r \mu_0 \tag{18}$$

$\mu$ and $\sigma$ denote the permeability and conductivity of the materials, respectively. $\mu_0$ is the vacuum permeability, given by $4\pi \times 10^{-7}$ H/m. For the GI steel material, the relative permeability $\mu_r$ and $\sigma$ are 800 and $6.99 \times 10^6$ S/m, respectively. The material thickness is 0.8 mm, and the minimum penetration depth is set to 0.4 mm, corresponding to half the thickness. This ensures that the induced eddy currents penetrate sufficiently to reflect the electrical properties of both the coating layer and the underlying metallic substrate. The target penetration depth of at least 0.4 mm motivated the choice of 50, 100, and 200 Hz for testing (Eq. (16)). For frequency selection, three measurements were collected for each steel sheet at 50 Hz, 100 Hz, and 200 Hz. The algorithm described in Fig. 7 was then applied to identify the frequency that yielded the best classification.

Centroid distances were calculated using the standard Euclidean distance. The results are summarized in Table 2. As shown in Table 2, the mean silhouette coefficients were positive for all evaluated groups at the three tested frequencies, indicating generally distinguishable clusters; however, positive mean values do not exclude local overlap between individual groups. For four of the six color categories, the minimum distance between group centroids was greatest at 100 Hz (Fig. 8). We therefore selected 100 Hz as the baseline inspection frequency from the three frequencies tested. Nevertheless, using measurements at additional frequencies may further improve classification accuracy, as discussed in the following section.

Table 2. Average silhouette coefficient of data groups by frequency and color

| Color | Frequency | group | $X_{group}$ | $X_{group} > 0$ | Color | Frequency | group | $X_{group}$ | $X_{group} > 0$ | Color | Frequency | group | $X_{group}$ | $X_{group} > 0$ |
|---|---|---|---|---|---|---|---|---|---|---|---|---|---|---|
| A | 50Hz | 1 | 0.9500 | O | B | 50Hz | 1 | 0.8616 | O | C | 50Hz | 1 | 0.9419 | O |
| | | 2 | 0.9660 | O | | | 2 | 0.9061 | O | | | 2 | 0.8051 | O |
| | | - | - | - | | | - | - | - | | | 3 | 0.5491 | O |
| | | - | - | - | | | - | - | - | | | 4 | 0.8798 | O |
| | 100Hz | 1 | 0.9253 | O | | 100Hz | 1 | 0.8872 | O | | 100Hz | 1 | 0.9018 | O |
| | | 2 | 0.9734 | O | | | 2 | 0.9749 | O | | | 2 | 0.7582 | O |
| | | - | - | - | | | - | - | - | | | 3 | 0.4872 | O |
| | | - | - | - | | | - | - | - | | | 4 | 0.8727 | O |
| | 200Hz | 1 | 0.9062 | O | | 200Hz | 1 | 0.8366 | O | | 200Hz | 1 | 0.8093 | O |
| | | 2 | 0.9480 | O | | | 2 | 0.942 | O | | | 2 | 0.8455 | O |
| | | - | - | - | | | - | - | - | | | 3 | 0.7354 | O |
| | | - | - | - | | | - | - | - | | | 4 | 0.4354 | O |
| **Color** | **Frequency** | **group** | $X_{group}$ | $X_{group} > 0$ | **Color** | **Frequency** | **group** | $X_{group}$ | $X_{group} > 0$ | **Color** | **Frequency** | **group** | $X_{group}$ | $X_{group} > 0$ |
| D | 50Hz | 1 | 0.8411 | O | E | 50Hz | 1 | 0.6791 | O | F | 50Hz | 1 | 0.8716 | O |
| | | 2 | 0.2232 | O | | | 2 | 0.7529 | O | | | 2 | 0.7223 | O |
| | | 3 | 0.8903 | O | | | 3 | 0.9261 | O | | | 3 | 0.8857 | O |
| | | - | - | - | | | 4 | 0.9691 | O | | | 4 | 0.6187 | O |
| | 100Hz | 1 | 0.7967 | O | | 100Hz | 1 | 0.8488 | O | | 100Hz | 1 | 0.894 | O |
| | | 2 | 0.7486 | O | | | 2 | 0.951 | O | | | 2 | 0.885 | O |
| | | 3 | 0.2120 | O | | | 3 | 0.8685 | O | | | 3 | 0.6202 | O |
| | | - | - | - | | | 4 | 0.7774 | O | | | 4 | 0.9317 | O |
| | 200Hz | 1 | 0.8143 | O | | 200Hz | 1 | 0.61 | O | | 200Hz | 1 | 0.8953 | O |
| | | 2 | 0.8979 | O | | | 2 | 0.7384 | O | | | 2 | 0.8471 | O |
| | | 3 | 0.7512 | O | | | 3 | 0.8867 | O | | | 3 | 0.8898 | O |
| | | - | - | - | | | 4 | 0.7655 | O | | | 4 | 0.8886 | O |

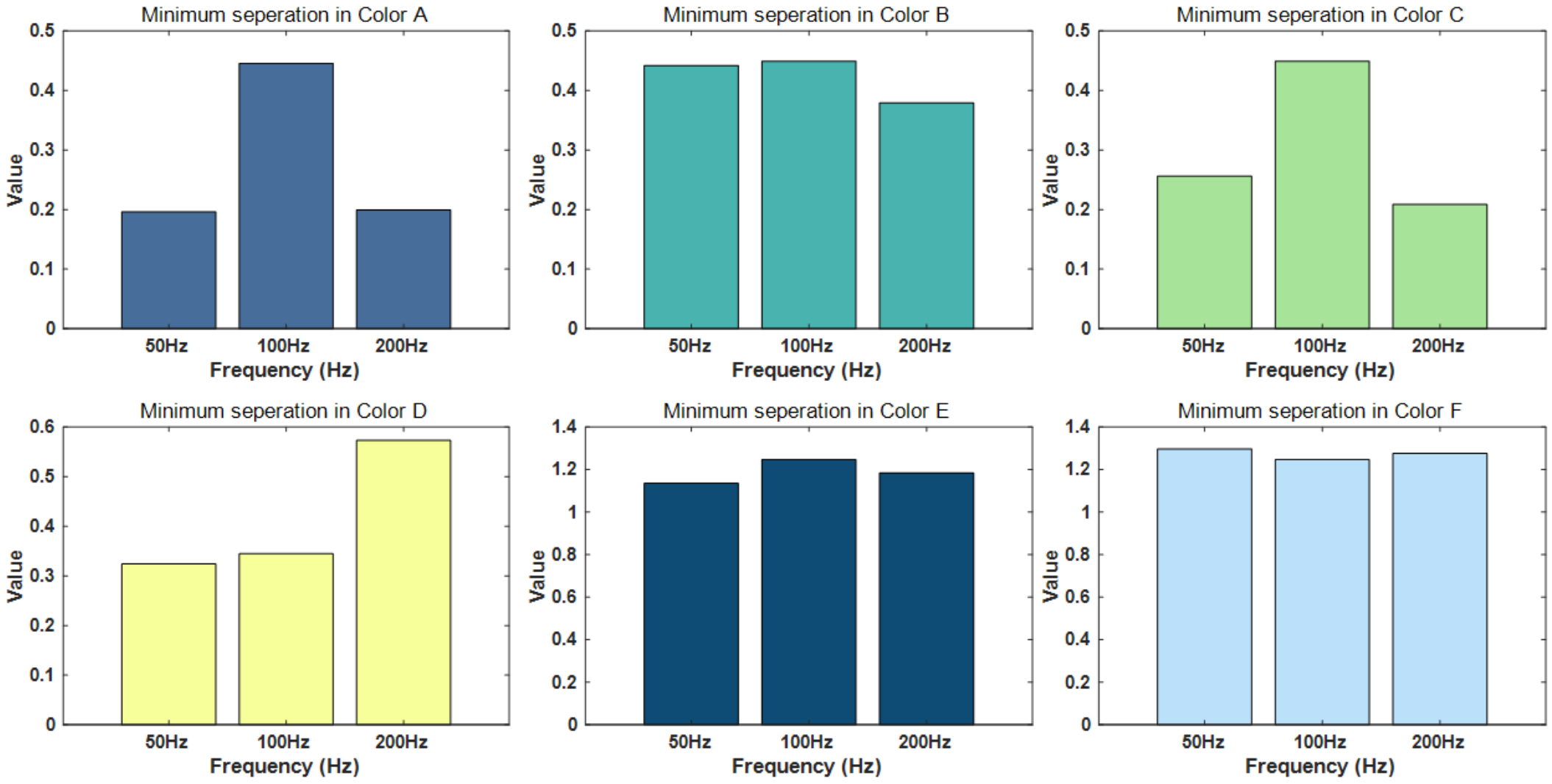

Fig. 8. Minimum distance between group centroids by color category and inspection frequency.

## 4. Material classification results

We evaluated a random forest classifier on 20 material types. The balanced baseline dataset contained 560 impedance measurements: 28 repeated measurements per class, acquired from the available specimens over multiple sessions. These were measurement counts, not counts of independently manufactured sheets. We randomly split the baseline measurements into training and test sets in a 7:3 ratio and used 15-fold cross-validation on the training set to calculate the mean F1-score and its standard deviation. Acquisition of a single impedance measurement took less than 1 s. Inference with the trained classifier also took less than 1 s.

Under the original validation protocol, the 100 Hz baseline model achieved a mean F1-score of 96.4% with a standard deviation of 3.6%. We examined the five material types with the lowest F1-scores in more detail. Figure 9 shows their impedance measurements.

The lowest F1-score among these types was 90.9%.

Table 3 lists the precision, recall, and F1-score for each of the five types.

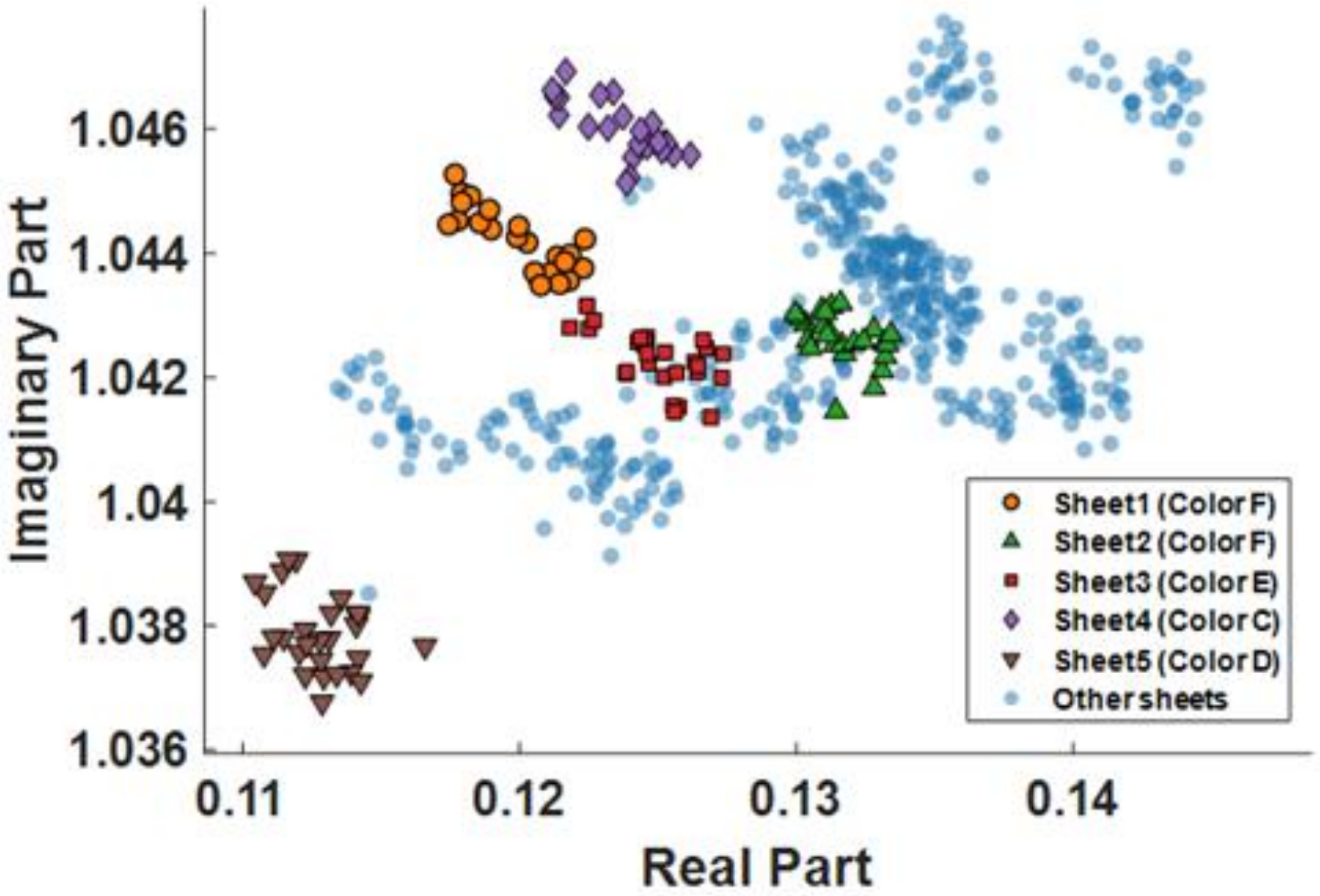

Fig. 9. Impedance measurements for the five selected sheet types.

Table 3. Baseline classification metrics for the five selected sheet types.

| Sheet name | Precision | Recall | F1-score |
| --- | --- | --- | --- |
| Sheet 1 (Color F) | 0.89 | 0.932 | 0.909 |
| Sheet 2 (Color F) | 0.948 | 0.904 | 0.923 |
| Sheet 3 (Color E) | 0.939 | 0.94 | 0.936 |
| Sheet 4 (Color C) | 0.976 | 0.936 | 0.951 |
| Sheet 5 (Color D) | 0.95 | 0.974 | 0.961 |

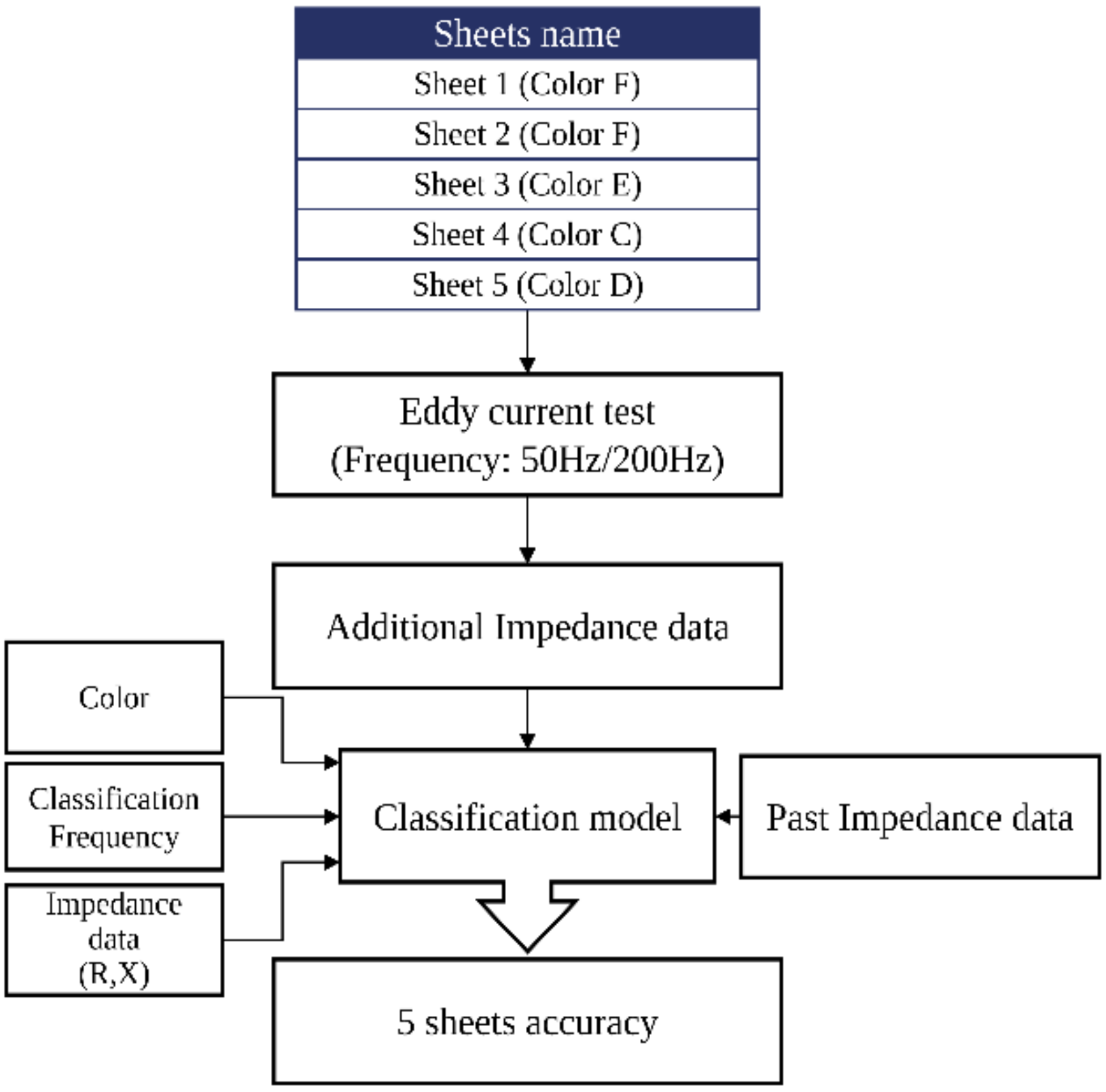

Fig. 10. Classification procedure incorporating measurements at multiple frequencies.

For each of the five selected types, we collected eight additional impedance measurements at 50 Hz and eight at 200 Hz. We included measurement frequency as an input feature and repeated the classification of all 20 types. Figure 10 shows the modified procedure.

With the additional measurements for the five selected types and frequency included as an input feature, the mean F1-score was 96.8% with a standard deviation of 3.3% under the original validation protocol. Table 4 gives the results for the five types; Fig. 11 shows their impedance measurements at the additional frequencies.

Table 4. Classification metrics for the five selected sheet types after the additional measurements.

| Sheet name | Precision | Recall | F1-score |
| --- | --- | --- | --- |
| Sheet 1 (Color F) | 0.937 | 0.940 | 0.937 |
| Sheet 2 (Color F) | 0.960 | 0.933 | 0.945 |
| Sheet 3 (Color E) | 0.959 | 0.986 | 0.971 |
| Sheet 4 (Color C) | 0.983 | 0.975 | 0.978 |
| Sheet 5 (Color D) | 1 | 0.981 | 0.990 |

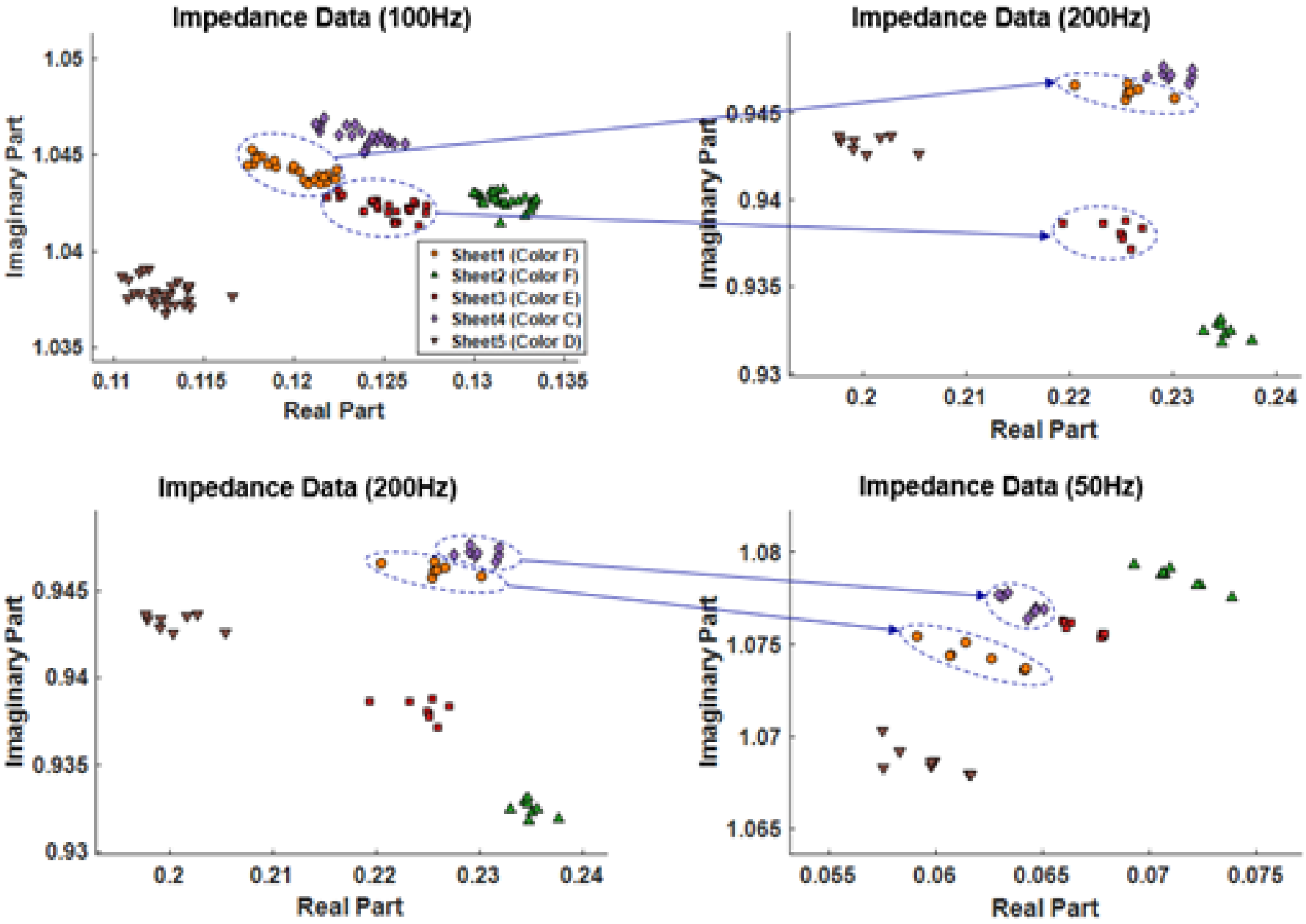

Fig. 11. Impedance measurements for the five selected sheet types at the additional frequencies.

Figure 12 shows a separate analysis of 560 archived measurements at 100 Hz. We pooled predictions from tests in which measurement dates were held out. The classifier used corrected impedance features and known color categories rather than camera-predicted categories. This analysis therefore excludes camera classification errors and differs from the 560-measurement baseline in its data, inputs, and validation protocol.

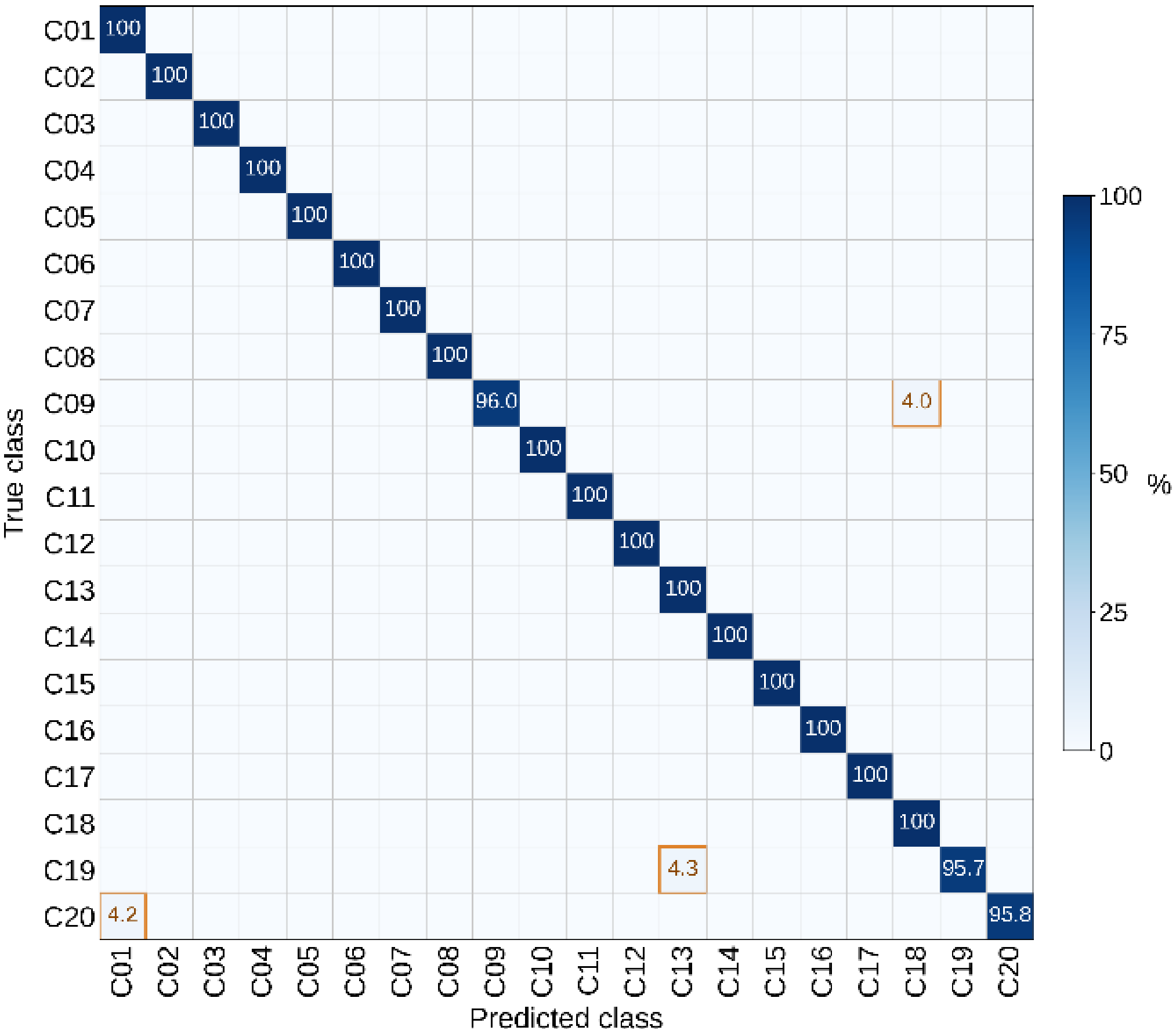

Fig. 12. Row-normalized confusion matrix (%) for 560 archival measurements across 20 classes. Rows show the true class and columns the predicted class. C01–C20 denote material types, not color categories. Blank cells indicate 0%; orange outlines mark misclassifications.

## 5. Conclusion

This work presents an automatic real-time material classification system for mixed-model production lines in the home appliance industry. The results demonstrated that impedance data can be effectively combined with simple observable attributes, such as color, to classify different material types. This finding highlights the potential of combining electromagnetic and visual information for non-destructive material identification without relying on direct mechanical property measurements. Under the original validation protocol, the mean F1-score was 96.4% at 100 Hz and 96.8% after targeted supplementation with 50 and 200 Hz measurements.

By enabling material classification at the early stages of production, incorrect material selection can be identified promptly, potentially reducing material-related defects, rework, and production disruptions. The classification results may also support the selection of appropriate process conditions for different material types. Furthermore, the proposed electromagnetic-field-based sensing approach may serve as a component of automated material identification and quality-assurance systems. When integrated with real-time classification algorithms, it may support automated decision-making and reduce reliance on manual material verification.

The present study has several limitations. First, the number of physically independent production-grade specimens was restricted; therefore, the classification dataset was constructed using repeated measurements of the available specimens across multiple measurement sessions. Second, the experiments were conducted under controlled laboratory conditions, and production-line disturbances such as mechanical vibration, dust contamination, uncontrolled illumination variation, long-term sensor drift, and changes in line speed were not independently evaluated. Consequently, the present results primarily demonstrate feasibility under the investigated conditions, and validation with a larger number of independently manufactured specimens and under production-line conditions is required to assess generalizability and robustness.

The proposed multimodal configuration also requires both electromagnetic and vision sensing hardware, which increases initial hardware cost and integration complexity compared with a single-sensor system. Potential benefits include reduced manual material verification, fewer material mix-ups, and lower scrap or rework associated with incorrect material selection. A quantitative return-on-investment assessment depends on production volume, existing sensing infrastructure, and material-related failure costs, and should therefore be evaluated for each manufacturing environment.

To bridge the gap between initial system design and real-world deployment, future work will focus on extensive field testing on active production lines. Specifically, upcoming studies will evaluate a broader spectrum of materials and processing conditions, with particular emphasis on systematically analyzing data-driven impacts of environmental and operational factors—such as vibration, dust, inconsistent lighting, and line speed—to further optimize system performance and robustness. Furthermore, economic feasibility, hardware deployment costs, and integration complexity will be thoroughly investigated to evaluate the system’s Return on Investment (ROI). These efforts will aim to simplify integration and lower adoption barriers for smaller-scale manufacturing operations.

## References

[1] X. Wan, M. Dresner, and Y. Zhang, In search of the negative relationship between product variety and inventory turnover, *Int. J. Prod. Econ.*, 225 (2020) 107581.

[2] Y. Wang, W. Zhao, and W. X. Wan, Needs-based product configurator design for mass customization using hierarchical attention network, *IEEE Trans. Autom. Sci. Eng.*, 18 (1) (2021) 195-204.

[3] S. Hasgul and A. S. Büyüksünetçi, Simulation modeling and analysis of a new mixed model production lines, *Proc. of Winter Simulation Conf.*, Orlando, FL, USA (2005) 1408-1412.

[4] M. Elyasi, Y. S. Seluck, O. Ö. Özener, and E. Coban, Imperialist competitive algorithm for unrelated parallel machine scheduling with sequence-and-machine-dependent setups and compatibility and workload constraints, *Comput. Ind. Eng.*, 190 (2024) 110086.

[5] S. A. Seyfi,and İhsan Yanıkoğlu, Optimizing washing machine production at Vestel: a matheuristic approach to planning and scheduling, *Int. J. Prod. Res* (2025)

[6] S. E. Hashemi-Petroodi, S. Thevenin, S. Kovalev, and A. Dolgui, Markov decision process for multi-manned mixed-model assembly lines with walking workers, *Int. J. Prod. Econ.*, 255 (2023) 108661.

[7] Q. Liu, X. Wei, Q. Wang, J. Song, J. Lv, Y. Liu, and O. Tang, An investigation of mixed-model assembly line balancing problem with uncertain assembly time in remanufacturing, *Comput. Ind. Eng.*, 198 (2024) 110676.

[8] X. Zhang, A. M. Fathollahi-Fard, G. Tian, Z. M. Yaseen, D. T. Pham, Q. Zhao, and J. Wu, Human-robot collaboration in mixed-flow assembly line balancing under uncertainty: an efficient discrete bees algorithm, *J. Ind. Inf. Integr.*, 41 (2024) 100676.

[9] S.-K. S. Fan, C.-H. Jen, C.-Y. Hsu, and Y.-L. Liao, A new double exponentially weighted moving average run-to-run control using a disturbance-accumulating strategy for mixed-product mode, *IEEE Trans. Autom. Sci. Eng.*, 18 (4) (2021) 1846-1859.

[10] M. Wang, H. Huang, and J. Li, Transient analysis of multiproduct Bernoulli serial lines with setups, *IEEE Trans. Autom. Sci. Eng.*, 18 (1) (2021) 135-147.

[11] Z. Zhang, Z. Zhao, S. Qin, S. Liu, and M. Zhou, Multi-product multi-stage multi-period resource allocation for minimizing batch-processing steel production cost, *IEEE Trans. Autom. Sci. Eng.*, 22 (2025) 5272-5283.

[12] J. He, G. Han, and Y. Feng, Phase transformation and plastic behavior of QP steel sheets: transformation kinetics-informed modeling and forming limit prediction, *Thin-Walled Struct.*, 173 (2022) 108977.

[13] Y. -D. Shim, J. Kim, C. Kim, J. Park, D. -W. Yang and E. -H. Lee, Evaluation of Mechanical Properties Considering Uncertainties for Hairpin Coils in Electric Vehicle Motor Manufacturing. *IEEE Access*, 12 (2024) 45318-45330.

[14] E.-H. Lee, T. B. Stoughton, and J. W. Yoon, A yield criterion through coupling of quadratic and non-quadratic functions for anisotropic hardening with non-associated flow rule, *Int. J. Plast.*, 99 (2017) 120-143.

[15] E.-H. Lee., D. Y. Yang, J.W. Yoon, and W. H. Yang, A manufacturing process using the infrared ray local heating method for seat cross members. *Int J Adv Manuf Technol* 89 (2017), 3299–3305.

[16] N. Bari and S. Kumar, Multi-stage single-point incremental forming: an experimental investigation of thinning and peak forming force, *J. Braz. Soc. Mech. Sci. Eng.*, 45 (2023) 137. doi: 10.1007/s40430-023-04055-7.

[17] N. Bari and S. Kumar, Multi-stage single-point incremental forming: an experimental investigation of surface roughness and forming time, *J. Mater. Eng. Perform.*, 32 (3) (2023) 1369-1381. doi: 10.1007/s11665-022-07183-8.

[18] Y. L. Dong and B. Pan, A review of speckle pattern fabrication and assessment for digital image correlation, *Exp. Mech.*, 57 (2017) 1161-1181.

[19] E. M. Mamros, S. M. Mayer, D. K. Banerjee, M. A. Iadicola, B. L. Kinsey, and J. Ha, Plastic anisotropy evolution of SS316L and modeling for novel cruciform specimen, *Int. J. Mech. Sci.*, 234 (2022) 107663.

[20] C. F. O. Dahlberg, Y. Saito, M. S. Öztop, and J. W. Kysar, Geometrically necessary dislocation density measurements associated with different angles of indentations, *Int. J. Plast.*, 54 (2014) 81-95.

[21] M. Idriss, O. Bartier, D. Guines, L. Leotoing, G. Mauvoisin, and X. Hernot, Instrumented indentation for determining stress and strain levels of pre-strained DC01 sheets, *Int. J. Mech. Sci.*, 238 (2023) 107833.

[22] M. Aghaie-Khafri, F. Honarvar, and S. Zanganeh, Characterization of grain size and yield strength in AISI 301 stainless steel using ultrasonic attenuation measurements, *J. Nondestr. Eval.*, 31 (2012) 191-196.

[23] D. R. Allen and C. M. Sayers, The measurement of residual stress in textured steel using an ultrasonic velocity combinations technique, *Ultrasonics*, 22 (4) (1984) 179-188.

[24] C. E. Campanella, A. Cuccovillo, C. Campanella, A. Yurt, and V. M. N. Passaro, Fibre Bragg Grating based strain sensors: review of technology and applications, *Sensors*, 18 (9) (2018) 3115.

[25] Y. D. Shim, C. Kim, J. Kim, and E.-H. Lee, Internal defect monitoring system design for aluminum conductor composite cores using a magnetic-coating interlayer in power transmission lines. *Int J Mech Mater Des* 22 (2026) 182.

[26] C. Kim, Y. –D. Shim, J. Kim, J. Gu, and E. -H. Lee, Electromagnetic field-based monitoring system for detecting water penetration in industrial concrete tanks. *Structural Health Monitoring* (2026) .

[27] Y. N. Butusova, V. V. Mishakin, and M. Kachanov, On monitoring the incubation stage of stress corrosion cracking in steel by the eddy current method, *Int. J. Eng. Sci.*, 148 (2020) 103212.

[28] M. Lu, X. Meng, R. Huang, L. Chen, A. Peyton, and W. Yin, A high-frequency phase feature for the measurement of magnetic permeability using eddy current sensor, *NDT E Int.*, 123 (2021) 102519.

[29] X. Chen and Y. He, Thermo-magneto-mechanical coupling dynamics of magnetic shape memory alloys, *Int. J. Plast.*, 129 (2020) 102686.

[30] B. Wang and L. Kari, A visco-elastic-plastic constitutive model of isotropic magneto-sensitive rubber with amplitude, frequency and magnetic dependency, *Int. J. Plast.*, 132 (2020) 102756.

[31] Z. Xu, X. Li, R. Zhang, J. Ma, D. Qiu, P. Li, and L. Peng, The effect of electric current on dislocation activity in pure aluminum: a 3D discrete dislocation dynamics study, *Int. J. Plast.*, 171 (2023) 103826.

[32] Y.-D. Shim, C. Kim, J. Kim, D. H. Yoon, W. Yang, and E.-H. Lee, Integrated modeling framework for the interactions of plastic deformation, magnetic fields, and electrical circuits: theory and applications to physics-informed real-time material monitoring, *Int. J. Plast.*, 184 (2025) 104212.

[33] D. P. Penumuru, S. Muthuswamy, and P. Karumbu, Material detection and tuning of machining parameters using machine vision and machine learning in drilling operations, *J. Mech. Sci. Technol.*, 39 (2025) 7023-7037. doi: 10.1007/s12206-025-1041-4.

[34] Q. Yan, Y. Feng, C. Zhang, P. Wang, P. Wu, W. Dong, J. Sun, and Y. Zhang, HVI: a new color space for low-light image enhancement, *Proc. of Computer Vision and Pattern Recognition*, Nashville, TN, USA (2025) 5678-5687.

[35] W.-T. Chen, Y.-J. Vong, S.-Y. Kuo, S. Ma, and J. Wang, RobustSAM: segment anything robustly on degraded images, *Proc. of Computer Vision and Pattern Recognition*, Seattle, WA, USA (2024) 4081-4091.

[36] Y. Xiong, B. Varadarajan, L. Wu, X. Xiang, F. Xiao, C. Zhu, X. Dai, D. Wang, F. Sun, F. Iandola, R. Krishnamoorthi, and V. Chandra, EfficientSAM: leveraged masked image pretraining for efficient segment anything, *Proc. of Computer Vision and Pattern Recognition*, Seattle, WA, USA (2024) 16111-16121.

[37] J. Zhang, W.-J. Kim, M. Yuan, H.-J. Kim, S.-J. Song, C.-W. Lee, and J.-D. Chung, Analytical approach to pulsed eddy current nondestructive evaluation of multilayered conductive structures, *J. Mech. Sci. Technol.*, 26 (2012) 3953-3958. doi: 10.1007/s12206-012-0911-8.

[38] J. García-Martín, J. Gómez-Gil, and E. Vázquez-Sánchez, Non-destructive techniques based on eddy current testing, *Sensors*, 11 (3) (2011) 2525-2565.

[39] S. Ghidoni, M. Finotto, and E. Menegatti, Automatic color inspection for colored wires in electric cables, *IEEE Trans. Autom. Sci. Eng.*, 12 (2) (2015) 596-607.

[40] H.-C. Shih and E.-R. Liu, Automatic reference color selection for adaptive mathematical morphology and application in image segmentation, *IEEE Trans. Image Process.*, 25 (10) (2016) 4665-4676.

[41] M. Rizzo, M. Marcuzzo, A. Zangari, A. Gasparetto, and A. Albarelli, Fruit ripeness classification: a survey, *Artif. Intell. Agric.*, 7 (2023) 44-57.

[42] N. Ravi, V. Gabeur, Y.-T. Hu, R. Hu, C. Ryali, T. Ma, et al., SAM 2: segment anything in images and videos, *Proc. of Int. Conf. on Learning Representations*, Singapore EXPO, Singapore (2025).

[43] S. Meshal and N. N. Kachouie, Silhouette analysis for performance evaluation in machine learning with applications to clustering, *Entropy*, 23 (6) (2021) 759.

[44] C.-H. Wu, C.-S. Ouyang, L.-W. Chen, and L.-W. Lu, A new fuzzy clustering validity index with a median factor for centroid-based clustering, *IEEE Trans. Fuzzy Syst.*, 23 (3) (2014) 701-718.